\documentclass[pdflatex,sn-mathphys-num]{sn-jnl}

\usepackage{amsmath,amssymb,amsfonts}
\usepackage{amsthm,mathrsfs}

\allowdisplaybreaks[4]
\theoremstyle{thmstyleone}
\newtheorem{theorem}{Theorem}[section]
\newtheorem{lemma}[theorem]{Lemma}
\newtheorem{proposition}[theorem]{Proposition}
\theoremstyle{thmstyletwo}
\newtheorem{remark}[theorem]{Remark}
\numberwithin{equation}{section}

\newcommand{\R}{\mathbb R}
\newcommand{\C}{\mathbb C}
\newcommand{\cT}{\mathcal T}
\newcommand{\ip}[2]{\left(#1,#2\right)}
\newcommand{\norm}[1]{\left\lVert#1\right\rVert}
\hypersetup{bookmarksdepth=2}
\begin{document}

\title[Normalized solutions of a nonlinear Dirac equation]{Normalized solutions of a nonlinear Dirac equation
with the MIT bag boundary condition}

\author[1]{\fnm{Hao} \sur{Wang}}\email{wanghao168@nenu.edu.cn}
\author*[2]{\fnm{Xiaojun} \sur{Chang}}\email{changxj100@nenu.edu.cn}

\affil[1]{\orgdiv{School of Mathematics and Statistics},
\orgname{Northeast Normal University},
\orgaddress{\city{Changchun}, \postcode{130024}, \state{Jilin}, \country{PR China}}}

\affil*[2]{\orgdiv{School of Mathematics and Statistics \& Center for Mathematics and Interdisciplinary Sciences},
\orgname{Northeast Normal University},
\orgaddress{\city{Changchun}, \postcode{130024}, \state{Jilin}, \country{PR China}}}

\abstract{\enlargethispage{24pt}%
Let $\Omega\subset\R^3$ be a bounded $C^2$ domain
with outward unit normal $\nu$. We study the nonlinear
Dirac problem
\[
\begin{cases}
-i\alpha\cdot\nabla u+m\beta u
=\mu u+|u|^{p-2}u
&\text{in }\Omega,\\
\bigl(I_4+i\beta(\alpha\cdot\nu)\bigr)u=0
&\text{on }\partial\Omega,\\
\displaystyle\int_\Omega |u|^2\,dx=a,
\end{cases}
\]
where $m>0$, $2<p\le3$, $a>0$ is the prescribed mass,
and $\mu\in\R$ is an unknown frequency.
Let $T$ denote the self-adjoint realization of
$-i\alpha\cdot\nabla+m\beta$ with the MIT bag boundary
condition, and let $\lambda_1$ be its first positive
eigenvalue. For every sufficiently small $a>0$, we
prove the existence of a normalized solution
$(\mu_a,u_a)\in(m,\lambda_1)\times D(T)$ satisfying
$\norm{u_a}_{H^1}\le C\sqrt a$.
Our approach is based on a mass-preserving spectral
reduction in the form domain $E=D(|T|^{\frac{1}{2}})$.
By exploiting the smallness of the prescribed mass,
we establish a uniform convexity estimate for suitable
auxiliary functionals in the positive spectral directions,
which enables us to prove that, for each such $a$,
every minimizing sequence for the reduced functional
is precompact in $E$, even at the Sobolev critical
exponent $p=3$.
For the solutions thus obtained, we further derive
small-mass expansions of the energy and frequency.
The first nonlinear corrections are determined by the
maximum of $\norm{\phi}_p^p$ on the $L^2$-unit sphere
of $\ker(T-\lambda_1)$. As $a\to0^+$, the $H^1$
distance from $\frac{u_a}{\sqrt a}$ to the set of
maximizers tends to zero. Both the remainder estimates
and the convergence are uniform over all reduced
minimizers.}



\maketitle

\section{Introduction}

Let $\Omega\subset\R^3$ be a bounded $C^2$ domain with outward unit normal $\nu$. For a prescribed mass $a>0$, we seek a frequency $\mu\in\R$ and a spinor $u:\Omega\to\C^4$ satisfying
\begin{equation}\label{eq:main}
\begin{cases}
-i\alpha\cdot\nabla u+m\beta u=\mu u+|u|^{p-2}u&\text{in }\Omega,\\
\bigl(I_4+i\beta(\alpha\cdot\nu)\bigr)u=0&\text{on }\partial\Omega,\\
\displaystyle\int_\Omega |u|^2\,dx=a,
\end{cases}
\end{equation}
where $m>0$ is the rest mass, $2<p\le3$, and
$\alpha_1,\alpha_2,\alpha_3,\beta$ are the standard Dirac
matrices.

The MIT bag boundary condition models the confinement
of relativistic particles in a bounded region and arises
in the infinite exterior mass limit for Dirac operators;
see~\cite{Arrizabalaga-2019}.
Let $\psi$ be a sufficiently regular solution of the
corresponding time-dependent Dirac equation
\[
i\partial_t\psi
=-i\alpha\cdot\nabla\psi+m\beta\psi
-|\psi|^{p-2}\psi,
\]
subject to the MIT bag boundary condition.
Its density and Dirac current are given by
$\rho=|\psi|^2$ and
$j=(\psi^\dagger\alpha_k\psi)_{k=1}^3$, respectively,
where $\psi^\dagger$ denotes the conjugate transpose
of $\psi$.
By substituting the evolution equation into
$\partial_t\rho=2\Re(\psi^\dagger\partial_t\psi)$,
we obtain the continuity equation
$\partial_t\rho+\operatorname{div}j=0$.
The boundary condition, together with $\beta^2=I_4$,
implies that $(\alpha\cdot\nu)\psi=i\beta\psi$
on $\partial\Omega$. Consequently,
\[
j\cdot\nu
=\psi^\dagger(\alpha\cdot\nu)\psi
=i\psi^\dagger\beta\psi.
\]
Since $\alpha\cdot\nu$ and $\beta$ are Hermitian,
$j\cdot\nu$ is both real and purely imaginary.
Thus $j\cdot\nu=0$ on $\partial\Omega$.
By the divergence theorem, it follows that
\[
\frac{d}{dt}\int_\Omega|\psi(t,x)|^2\,dx
=-\int_{\partial\Omega}j\cdot\nu\,dS=0.
\]
Seeking standing waves of the form
$\psi(t,x)=e^{-i\mu t}u(x)$ with prescribed $L^2$
mass thus leads naturally to problem~\eqref{eq:main}.

Normalized solutions of nonlinear Schr\"odinger equations
on bounded domains have been extensively studied. 
For instance, see \cite{NTV2014,PV2017}.
In the Sobolev critical case, Noris, Tavares, and
Verzini~\cite[Theorem~1.11]{NTV2019} established the
existence of positive local minimizers for sufficiently
small prescribed masses.
Mountain-pass solutions were subsequently studied by
Pierotti, Verzini, and Yu~\cite{PVY2025} and
Song and Zou~\cite{SongZou-2026}.
More recently, Chang, Liu, and Yan~\cite{CLY2026}
obtained positive mountain-pass solutions on general
smooth bounded domains for all sufficiently small masses. These developments motivate the study of normalized
solutions in confined relativistic models. In contrast
to Schr\"odinger equations, the corresponding Dirac
problems involve strongly indefinite energy functionals.

Variational methods for nonlinear Dirac equations in
$\R^3$ with prescribed frequencies were developed by
Esteban and S\'er\'e~\cite{Esteban-1995} and Bartsch and
Ding~\cite{Bartsch-2006}. When the mass is prescribed
instead, the frequency appears as a Lagrange multiplier
associated with the $L^2$ constraint.
In studying bifurcation from the edge of a spectral gap,
Buffoni and Jeanjean~\cite{BuffoniJeanjean-1993} developed
a constrained reduction for a semilinear elliptic problem.
Buffoni, Esteban, and S\'er\'e~\cite{Buffoni-2006}
subsequently combined penalization, variational reduction,
and the mountain-pass theorem to obtain normalized solutions
of strongly indefinite semilinear equations.

Normalized solutions have been constructed for the
Maxwell--Dirac system~\cite{Nolasco-2021} and the
Klein--Gordon--Dirac system~\cite{CotiZelati-2023}.
For a nonlinear Dirac equation in $\R^3$, Coti Zelati and
Nolasco~\cite{CotiZelati-2025} established existence with
unit $L^2$ norm under suitable assumptions on the
nonlinearity and for sufficiently small coupling parameters.
Their result covers, in particular, pure-power nonlinearities
with $2<p\le\frac{8}{3}$.
For the nonrelativistic limit of normalized solutions,
we refer to~\cite{Chen-2024,ChenGuoYu-2026}.

For Dirac equations in $\R^3$ with spatially dependent
nonlinearities of the form $f(x,|u|)u$,
Bahrouni et al.~\cite{Bahrouni-2023} established the
existence and multiplicity of normalized solutions for
sufficiently small masses by combining perturbation
methods, Lyapunov--Schmidt reduction, and
Lusternik--Schnirelmann theory.
Ding, Yu, and Zhao~\cite{Ding-2023} constructed normalized
solitary waves for $K(x)|u|^{p-2}u$ with
$2<p<\frac{8}{3}$ under suitable assumptions on the
bounded coefficient $K$. For the singular weight $K(x)=|x|^{-b}$,
$0<b<1$, we obtained normalized solutions at small masses
for $2<p<3-b$ using a compact weighted embedding
\cite{WangChang-2026}. For a focusing lower power and a defocusing higher power
with the same weight, we used convex truncation and uniform
$L^\infty$ estimates to treat higher exponents at or above
the weighted Sobolev-critical value $3-b$, provided the
lower exponent is subcritical~\cite{WangChang-competing-2026}.

Beyond the Euclidean setting, He and Ji~\cite{HeJi-2026}
studied normalized Dirac equations on noncompact metric
graphs with localized nonlinearities.
On closed spin manifolds, Bartsch and Xu~\cite{BartschXu-2021}
established compactness of Palais--Smale sequences
below a suitable energy threshold for nonlinear Dirac
equations with critical growth.
Related boundary value problems for nonlinear Dirac
equations and systems on compact spin manifolds have
been investigated in
\cite{DingLi-2018,DongTangZhang-2025,WenZhao-2024}.

For the MIT bag model, the associated linear Dirac
operator has been extensively studied, particularly
with regard to its self-adjointness, spectral properties,
and asymptotic limits
(see~\cite{Arrizabalaga-2017,Arrizabalaga-2023,OurmieresVega-2018}).
Here we exploit the discrete spectral structure of this
operator to construct normalized solutions of
\eqref{eq:main}, including the Sobolev critical case, and
to describe their small-mass behavior.

To formulate~\eqref{eq:main} variationally, we consider the
Dirac operator
$T=-i\alpha\cdot\nabla+m\beta$ with domain
\[
D(T)=\left\{u\in H^1(\Omega;\C^4):\bigl(I_4+i\beta(\alpha\cdot\nu)\bigr)u=0\ \text{on }\partial\Omega\right\},
\]
where the boundary condition is understood in the trace
sense. The operator $T$ is self-adjoint in
$L^2(\Omega;\C^4)$~\cite[Proposition~3.3]{Behrndt-2020}.
Unlike the free Dirac operator in $\R^3$, $T$ has a discrete
spectrum, unbounded in both directions, with
$\sigma(T)\cap[-m,m]=\varnothing$~\cite[Lemma~1.2]{Arrizabalaga-2023}.
We denote by $\lambda_1>m$ its first positive eigenvalue.
We construct normalized solutions with frequencies
in $(m,\lambda_1)$, an interval in the resolvent set of
$T$ that lies in the positive spectrum of the free
Dirac operator in $\R^3$.

Let $P^\pm$ be the positive and negative spectral projections
of $T$. Set
\[
E=D\bigl(|T|^{\frac{1}{2}}\bigr)=E^+\oplus E^-,\quad
\norm{u}_E=\norm{|T|^{\frac{1}{2}}u}_2,
\]
where $E^\pm=P^\pm E$, and write $u^\pm=P^\pm u$ for
$u\in E$. By the graph norm estimate for $T$, complex
interpolation, and the Sobolev embedding theorem, it follows
that
\[
E\hookrightarrow H^{\frac{1}{2}}(\Omega;\C^4)
\hookrightarrow L^3(\Omega;\C^4).
\]
The energy functional associated with~\eqref{eq:main}
is therefore well defined on $E$ for $2<p\le3$:
\begin{equation}\label{eq:energy}
I(u)=\frac{1}{2}\left(\norm{u^+}_E^2-\norm{u^-}_E^2\right)-\frac{1}{p}\int_\Omega |u|^p\,dx.
\end{equation}
Set $S_a=\{u\in E:\norm{u}_2^2=a\}$. The critical points
of $I$ on $S_a$ correspond to weak solutions of~\eqref{eq:main}
in the sense specified in Section~\ref{sec:setting}.

Since $\inf\limits_{S_a} I=-\infty$, direct minimization
on the mass constraint is not possible. At the Sobolev
critical exponent $p=3$, a further difficulty arises:
the embedding $E\hookrightarrow L^3(\Omega;\C^4)$ is not
compact, even when restricted to $E^+$
(see Lemma~\ref{lem:MIT}).

Our first result establishes existence throughout the
range $2<p\le3$.

\begin{theorem}\label{thm:main}
Let $\Omega\subset\R^3$ be a bounded $C^2$ domain, $m>0$, and $2<p\le3$. There exist $a_*>0$ and $C>0$, depending only on $\Omega,m,p$, such that, for every $a\in(0,a_*)$, problem~\eqref{eq:main} has a solution $(\mu_a,u_a)\in(m,\lambda_1)\times D(T)$ satisfying
\begin{equation}\label{eq:main-bounds}
\norm{u_a}_{H^1}\le C\sqrt a,\quad\norm{u_a^-}_E\le Ca^{\frac{p-1}{2}},
\end{equation}
and
\begin{equation}\label{eq:main-level}
0<I(u_a)<\frac{\lambda_1a}{2},\quad\lambda_1-Ca^{\frac{p-2}{2}}\le\mu_a<\lambda_1.
\end{equation}
\end{theorem}

To prove Theorem~\ref{thm:main}, we adapt the constrained
reduction of Buffoni and
Jeanjean~\cite[Section~2]{BuffoniJeanjean-1993}
(see also~\cite{Bahrouni-2023,WangChang-competing-2026})
to the spectral subspaces of $T$. For each admissible
$v\in S_a\cap E^+$, we define the reduced functional
$J(v)$ by maximizing $I(tv+w)$ over a closed ball in
$E^-$, with $t>0$ chosen so that $tv+w\in S_a$.
For fixed $a$, the ball is independent of $v$, and
$t$ depends only on $w$.

A key step in the proof is to recover compactness
of minimizing sequences for the reduced functional
at the Sobolev critical exponent. An energy comparison shows that every minimizing sequence
eventually lies in a closed ball in $E^+$ of radius
$O(\sqrt a)$ whose intersection with $S_a$ is contained
in the domain of $J$. By compactness in $L^2$ and weak
lower semicontinuity of the form norm, any weak limit $v$
of such a sequence belongs to this intersection.

Fix the maximizer $w\in E^-$ associated with $v$.
The auxiliary functional $F_w(x)=I(tx+w)$ satisfies
$F_w\le J$ on the admissible set, with equality at $v$.
On the positive spectral ball, the nonlinear contribution
to its Hessian is bounded by $Ca^{\frac{p-2}{2}}$ in the
form norm. Thus, for sufficiently small $a$, the
functional $F_w$ is uniformly strongly convex on this
ball. By exploiting this convexity estimate, we prove
that, for each such $a$, every minimizing sequence for
$J$ is precompact in $E$, even though the embedding
$E\hookrightarrow L^3$ is not compact.

The critical point $u_a$ of $I$ on $S_a$ obtained from
a reduced minimizer is initially a weak solution in $E$.  By combining the smallness of
$\norm{u_a}_E$ with a contraction argument in both
$L^3$ and $L^6$, we prove that $u_a\in D(T)$ and
$\norm{u_a}_{H^1}\le C\sqrt a$.

We next investigate the small-mass behavior of the
solutions obtained by reduced minimization.
By~\eqref{eq:main-level}, $\mu_a\to\lambda_1$ as $a\to0^+$.
Since $\lambda_1$ has even complex multiplicity
\cite[Lemma~1.2]{Arrizabalaga-2023}, the convergence of the
frequencies does not by itself determine the limiting
profiles of $\frac{u_a}{\sqrt a}$.
 Set
\[
\mathcal E_1=\ker(T-\lambda_1),\quad
\mathcal S_1=\{\phi\in\mathcal E_1:\norm{\phi}_2=1\}.
\]
The quadratic part of $I$ attains its minimum on
$S_a\cap E^+$ precisely on $\sqrt a\,\mathcal S_1$.
By Lemma~\ref{lem:reduced}, we have, uniformly for
$\phi\in\mathcal S_1$,
\[
J(\sqrt a\,\phi)
=\frac{\lambda_1a}{2}
-\frac{a^{\frac{p}{2}}}{p}\norm{\phi}_p^p
+O(a^{p-1}).
\]
Since $p-1>\frac{p}{2}$, this expansion suggests that
reduced minimization selects the maximizers of
$\norm{\phi}_p^p$ on $\mathcal S_1$. We therefore define
\begin{equation}\label{eq:selection-set}
M_p=\max\limits_{\phi\in\mathcal S_1}\int_\Omega|\phi|^p\,dx,\quad\mathcal M_p=\left\{\phi\in\mathcal S_1:\int_\Omega|\phi|^p\,dx=M_p\right\}.
\end{equation}
The finite-dimensionality of $\mathcal E_1$
ensures that $\mathcal M_p$ is nonempty.
Let $P_1$ denote the $L^2$-orthogonal projection
onto $\mathcal E_1$ and set $Q_1=\mathrm{Id}-P_1$.

Our second result shows that every limiting profile
maximizes the $L^p$ norm on $\mathcal S_1$ and
quantifies the first nonlinear corrections to the
energy and frequency, uniformly over all reduced
minimizers.

\begin{theorem}\label{thm:asymptotics}
Let $\Omega$, $m$, and $p$ be as in Theorem~\ref{thm:main}.
For each sufficiently small $a>0$, let $v_a$ be any minimizer
of the reduced functional $J$ given by
Proposition~\ref{prop:minimizer}, and let $(\mu_a,u_a)$
be the associated normalized solution. Then, as $a\to0^+$,
\begin{equation}\label{eq:main-asymptotics}
I(u_a)=\frac{\lambda_1a}{2}-\frac{M_p}{p}a^{\frac{p}{2}}+O(a^{p-1}),\quad\mu_a=\lambda_1-M_pa^{\frac{p-2}{2}}+O(a^{p-2}).
\end{equation}
Moreover,
\begin{equation}\label{eq:complement-bound}
\norm{Q_1u_a}_{H^1}\le Ca^{\frac{p-1}{2}}
\end{equation}
and
\begin{equation}\label{eq:profile-limit}
\operatorname{dist}_{H^1}\left(\frac{u_a}{\sqrt a},\mathcal M_p\right)\to0\quad\text{as }a\to0^+.
\end{equation}
In particular, for every sequence $a_n\to0^+$, there exist a subsequence $\{a_{n_k}\}$ and $\phi\in\mathcal M_p$ such that
\[
\frac{u_{a_{n_k}}}{\sqrt{a_{n_k}}}\to\phi\quad\text{in }H^1(\Omega;\C^4).
\]
Each $\phi\in\mathcal M_p$ satisfies
\begin{equation}\label{eq:selection-equation}
P_1\bigl(|\phi|^{p-2}\phi\bigr)=M_p\phi.
\end{equation}
The estimates in~\eqref{eq:main-asymptotics}--\eqref{eq:complement-bound} and the convergence in~\eqref{eq:profile-limit} are uniform over all reduced minimizers.
\end{theorem}

If $\dim_\C\mathcal E_1=2$, which holds in particular
when $\Omega$ is a ball~\cite[Proposition~B.3]{Arrizabalaga-2023},
then, by time-reversal symmetry, all elements of
$\mathcal S_1$ have the same pointwise norm almost
everywhere in $\Omega$. In this case, $\mathcal M_p=\mathcal S_1$, and
the distance in~\eqref{eq:profile-limit} is
$O(a^{\frac{p-2}{2}})$ (see Remark~\ref{rem:double-eigenvalue}).

In Section~\ref{sec:setting}, we recall the properties of $T$
and introduce the variational formulation of~\eqref{eq:main}.
We carry out the spectral reduction in Section~\ref{sec:reduction},
establish compactness and prove Theorem~\ref{thm:main} in
Section~\ref{sec:existence}, and derive the small-mass
asymptotics stated in Theorem~\ref{thm:asymptotics} in
Section~\ref{sec:asymptotics}.

\section{Operator and variational setting}\label{sec:setting}

Throughout the paper, we fix $\Omega$, $m$, and $p$ as in Theorem~\ref{thm:main}. Unless otherwise stated, $C$ denotes a positive constant depending only on these parameters and may vary from line to line.

For $1\le r\le\infty$, we write $\norm{u}_r=\norm{u}_{L^r(\Omega;\C^4)}$ and denote by $\norm{u}_{H^s}$ the norm of $u$ in $H^s(\Omega;\C^4)$. The same notation is used for real-valued functions.

We work over $\C$ in spectral theory and interpolation. In particular, the multiplicity of an eigenvalue $\lambda$ is $\dim_\C\ker(T-\lambda)$. In the variational arguments, we regard $L^2(\Omega;\C^4)$ and $E$ as real Hilbert spaces and use the real $L^2$ inner product
\[
\ip{u}{v}_2=\Re\int_\Omega u\cdot\overline v\,dx.
\]
Here the dot denotes the complex bilinear Euclidean product on $\C^4$.

\subsection{The MIT bag Dirac operator and its form domain}

We use the Dirac matrices
\[
\alpha_j=\begin{pmatrix}0&\sigma_j\\ \sigma_j&0\end{pmatrix},\quad
\beta=\begin{pmatrix}I_2&0\\0&-I_2\end{pmatrix},
\]
where $\sigma_1,\sigma_2,\sigma_3$ are the Pauli matrices.
Then
\[
\alpha_j\alpha_k+\alpha_k\alpha_j=2\delta_{jk}I_4,\quad
\alpha_j\beta+\beta\alpha_j=0,\quad
\beta^2=I_4,\quad 1\le j,k\le3.
\]
We recall the spectral properties of the MIT bag operator $T$ and establish the estimates needed for the variational formulation.

\begin{lemma}\label{lem:MIT}
The operator $T$ is self-adjoint with compact resolvent and has spectrum
\[
\sigma(T)=\{\pm\lambda_j:j\ge1\},\quad m<\lambda_1<\lambda_2<\cdots,\quad\lambda_j\to+\infty\quad\text{as }j\to\infty.
\]
Each eigenvalue has finite even multiplicity. Moreover, there exists $C>0$ such that
\begin{equation}\label{eq:graph-estimate}
\norm{u}_{H^1}\le C\norm{Tu}_2,\quad u\in D(T).
\end{equation}
The form domain $E$ embeds continuously into $H^{\frac{1}{2}}(\Omega;\C^4)$. For $2\le r\le3$, the embedding
\begin{equation}\label{eq:embedding}
E\hookrightarrow L^r(\Omega;\C^4)
\end{equation}
is continuous and is compact precisely when $r<3$. At $r=3$, the restrictions of this embedding to $E^+$ and $E^-$ are both noncompact.
\end{lemma}

\begin{proof}
By~\cite[Proposition~3.3]{Behrndt-2020}, $T$ is self-adjoint. Since the boundary condition in~\eqref{eq:main} corresponds to $\tau=0$, the assertions on the spectrum and the multiplicities of the eigenvalues follow from~\cite[Lemma~1.2]{Arrizabalaga-2023}.

In particular, $0\in\rho(T)$, where $\rho(T)$ denotes the resolvent set of $T$. Hence $T^{-1}\in\mathcal L(L^2,L^2)$ and $T^{-1}(L^2)=D(T)\subset H^1$. 
Since the embedding $H^1\hookrightarrow L^2$ is continuous
and $T^{-1}$ is bounded on $L^2$, its graph as an operator
from $L^2$ to $H^1$ is closed.
By the closed graph theorem,
$T^{-1}\in\mathcal L(L^2,H^1)$, which proves
\eqref{eq:graph-estimate}.
 The compact embedding $H^1\hookrightarrow L^2$ then ensures that $T^{-1}$ is compact on $L^2$.

For $u\in D(T)$, we have $\norm{Tu}_2\le C\norm{u}_{H^1}$. Together with~\eqref{eq:graph-estimate}, this estimate shows that the graph norm of $T$ is equivalent to the $H^1$ norm on $D(T)$. Moreover, $D(|T|)=D(T)$, $\norm{|T|u}_2=\norm{Tu}_2$ for $u\in D(T)$, and $|T|\ge m$. By the spectral theorem and complex interpolation, we obtain
\[
E=[L^2(\Omega;\C^4),D(T)]_{\frac{1}{2}}\hookrightarrow[L^2(\Omega;\C^4),H^1(\Omega;\C^4)]_{\frac{1}{2}}=H^{\frac{1}{2}}(\Omega;\C^4),
\]
where both equalities hold with equivalent norms. The last equality follows by extension to $\R^3$ and restriction to $\Omega$. By the Sobolev and Rellich embedding theorems, the embedding~\eqref{eq:embedding} is continuous for $2\le r\le3$ and compact for $2\le r<3$.

To prove noncompactness at $r=3$, fix $x_0\in\Omega$ and $0\ne\zeta\in C_c^\infty(B_1(0);\C^4)$. For sufficiently small $\varepsilon>0$, set
\[
\zeta_\varepsilon(x)=\varepsilon^{-1}\zeta\left(\frac{x-x_0}{\varepsilon}\right).
\]
Then $\zeta_\varepsilon\in C_c^\infty(\Omega;\C^4)\subset D(T)$. By scaling, $\norm{\zeta_\varepsilon}_2=O(\varepsilon^{\frac{1}{2}})$ and $\norm{T\zeta_\varepsilon}_2=O(\varepsilon^{-\frac{1}{2}})$. Hence
\[
\norm{\zeta_\varepsilon}_E^2=\ip{|T|\zeta_\varepsilon}{\zeta_\varepsilon}_2\le\norm{T\zeta_\varepsilon}_2\norm{\zeta_\varepsilon}_2\le C_\zeta.
\]
Since $\zeta_\varepsilon\to0$ in $L^2$, any strong $L^3$ limit along a sequence $\varepsilon_n\downarrow0$ would have to be zero. This is impossible because $\norm{\zeta_\varepsilon}_3=\norm{\zeta}_{L^3(\R^3)}>0$.

Finally, let $\mathscr C_{\mathrm{ch}} u=i\beta\alpha_2\overline u$ be the charge conjugation of $u$. By~\cite[Appendix~A]{Arrizabalaga-2023} with $\tau=0$, we have
\[
\mathscr C_{\mathrm{ch}} D(T)=D(T),\quad T\mathscr C_{\mathrm{ch}} u=-\mathscr C_{\mathrm{ch}} Tu,\quad u\in D(T).
\]
If $Tu=\lambda u$, then $T\mathscr C_{\mathrm{ch}} u=-\lambda\mathscr C_{\mathrm{ch}} u$. It follows from the spectral decomposition of $T$ that $\mathscr C_{\mathrm{ch}} E^\pm=E^\mp$ and
$\norm{\mathscr C_{\mathrm{ch}} u}_E=\norm{u}_E$ for $u\in E$. Since $|\mathscr C_{\mathrm{ch}} u|=|u|$ a.e.\ in $\Omega$, the embedding $E^+\hookrightarrow L^3$ is compact if and only if $E^-\hookrightarrow L^3$ is compact. As $E=E^+\oplus E^-$, we conclude from the noncompactness of $E\hookrightarrow L^3$ that neither embedding is compact.
\end{proof}

With the inner product
$\ip{u}{v}_E=\ip{|T|^{\frac{1}{2}}u}{|T|^{\frac{1}{2}}v}_2$,
the decomposition $E=E^+\oplus E^-$ is orthogonal
in both $L^2$ and $E$. By the spectral theorem,
\begin{equation}\label{eq:spectral-bounds}
\norm{u}_E^2\ge\lambda_1\norm{u}_2^2,
\quad u\in E.
\end{equation}
Together with the Cauchy--Schwarz inequality,
this yields
\[
|\ip{f}{z}_2|
\le\lambda_1^{-\frac{1}{2}}\norm{f}_2\norm{z}_E,
\quad f\in L^2(\Omega;\C^4),\ z\in E.
\]
We may therefore identify $L^2(\Omega;\C^4)$ with
a subspace of the real dual $E^*$ via the pairing
\[
\langle f,z\rangle=\ip{f}{z}_2,\quad z\in E.
\]

The quadratic form of $T$ defines $\cT:E\to E^*$ by
\[
\langle\cT u,z\rangle=\ip{u^+}{z^+}_E-\ip{u^-}{z^-}_E=\ip{u^+-u^-}{z}_E,\quad u,z\in E.
\]
By the Riesz representation theorem, for each $f\in E^*$ there exists a unique $y_f\in E$ such that $\langle f,z\rangle=\ip{y_f}{z}_E$ for all $z\in E$. From the definition of $\cT$ we have
\[
\cT(y_f^+-y_f^-)=f,\quad\norm{\cT u}_{E^*}=\norm{u^+-u^-}_E=\norm{u}_E .
\]
Thus $\cT$ is an isometric isomorphism. Using $Tu=|T|(u^+-u^-)$, we obtain
\begin{equation}\label{eq:form-operator-agreement}
\langle\cT u,z\rangle=\ip{Tu}{z}_2,\quad u\in D(T),\ z\in E.
\end{equation}
If $\cT u=f\in L^2(\Omega;\C^4)$, then $\cT(T^{-1}f)=f$ by~\eqref{eq:form-operator-agreement}. Since $\cT$ is injective,
\begin{equation}\label{eq:domain-identification}
u=T^{-1}f\in D(T).
\end{equation}

\subsection{Variational formulation}

Set $\mathcal N(u)=\frac{1}{p}\norm{u}_p^p$. By~\eqref{eq:energy}, $I(u)=\frac{1}{2}\langle\cT u,u\rangle-\mathcal N(u)$.

\begin{lemma}\label{lem:nonlinear}
The functional $\mathcal N:E\to\R$ is convex and of class $C^2$. For $u\in E$,
\begin{equation}\label{eq:N-bounds}
\mathcal N(u)\le C\norm{u}_E^p,\quad
\norm{\mathcal N'(u)}_{E^*}\le C\norm{u}_E^{p-1},\quad
\norm{\mathcal N''(u)}_{\mathcal L(E,E^*)}\le C\norm{u}_E^{p-2}.
\end{equation}
\end{lemma}

\begin{proof}
Set $\mathcal P(s)=\frac{1}{p}|s|^p$ for $s\in\C^4$,
where we regard $\C^4$ as a real vector space.
For $u,h,k\in E$ and $|t|,|s|\le1$, the derivatives
$\partial_t\mathcal P(u+th+sk)$ and
$\partial_s\partial_t\mathcal P(u+th+sk)$ are bounded
in absolute value by
$C(|u|+|h|+|k|)^{p-1}|h|$ and
$C(|u|+|h|+|k|)^{p-2}|h||k|$, respectively.
Both dominating functions belong to $L^1(\Omega)$
by H\"older's inequality and~\eqref{eq:embedding}.
Differentiating under the integral sign, we obtain
the real directional derivatives
\[
\begin{aligned}
\mathcal N'(u)[h]&=\int_\Omega |u|^{p-2}\Re(u\cdot\overline h)\,dx,\\
\mathcal N''(u)[h,k]&=\int_\Omega |u|^{p-2}\Re(h\cdot\overline k)\,dx +(p-2)\int_\Omega |u|^{p-4}\Re(u\cdot\overline h)\Re(u\cdot\overline k)\,dx,
\end{aligned}
\]
where the last integrand is defined to be zero at $u=0$. In particular, $\mathcal N''(u)[h,h]\ge0$, so $\mathcal N$ is convex. By H\"older's inequality,
\[
|\mathcal N'(u)[h]|\le\norm{u}_p^{p-1}\norm{h}_p,\quad |\mathcal N''(u)[h,k]|\le(p-1)\norm{u}_p^{p-2}\norm{h}_p\norm{k}_p.
\]
Together with~\eqref{eq:embedding} for $r=p$, these estimates prove~\eqref{eq:N-bounds}.

We now verify that these expressions define the first and second Fr\'echet derivatives of $\mathcal N$. To this end, we establish
\begin{equation}\label{eq:pointwise-hessian}
\norm{D^2\mathcal P(s)-D^2\mathcal P(t)}_{\mathrm{op}}\le C|s-t|^{p-2},\quad s,t\in\C^4,
\end{equation}
where $\norm{\cdot}_{\mathrm{op}}$ denotes the operator norm induced by the Euclidean norm on $\C^4\simeq\R^8$. Since $D^2\mathcal P(\rho s)=\rho^{p-2}D^2\mathcal P(s)$ for $\rho>0$, it suffices to prove~\eqref{eq:pointwise-hessian} when $|s-t|=1$. If $|s|\le2$, then $|t|\le3$, and hence
\[
\norm{D^2\mathcal P(s)-D^2\mathcal P(t)}_{\mathrm{op}}\le C\bigl(|s|^{p-2}+|t|^{p-2}\bigr)\le C.
\]
If $|s|>2$, then
\[
|s+\theta(t-s)|\ge |s|-\theta|t-s|\ge |s|-1>1,\quad 0\le\theta\le1.
\]
Since $p\le3$ and $|s-t|=1$, we have
\[
\left\|\frac{d}{d\theta}D^2\mathcal P\bigl(s+\theta(t-s)\bigr)\right\|_{\mathrm{op}}\le C|s+\theta(t-s)|^{p-3}|t-s|\le C,\quad 0\le\theta\le1.
\]
It follows that
\[
\norm{D^2\mathcal P(s)-D^2\mathcal P(t)}_{\mathrm{op}}\le C.
\]
From~\eqref{eq:embedding}, \eqref{eq:pointwise-hessian} and H\"older's inequality, we have
\[
\norm{\mathcal N''(u)-\mathcal N''(v)}_{\mathcal L(E,E^*)}\le C\norm{u-v}_p^{p-2}\le C\norm{u-v}_E^{p-2},\quad u,v\in E .
\]
By Taylor's formula in one variable and~\eqref{eq:N-bounds}, we obtain
\[
\bigl|\mathcal N(u+h)-\mathcal N(u)-\mathcal N'(u)[h]\bigr|
\le C(\norm{u}_E+\norm{h}_E)^{p-2}\norm{h}_E^2.
\]
It follows that $\mathcal N$ is Fr\'echet differentiable. Moreover, by the above H\"older estimate for $\mathcal N''$, we have
\[
\begin{aligned}
&\norm{\mathcal N'(u+h)-\mathcal N'(u)-\mathcal N''(u)[h]}_{E^*}\\
&\quad\le\int_0^1
\norm{\mathcal N''(u+th)-\mathcal N''(u)}_{\mathcal L(E,E^*)}\norm{h}_E\,dt
\le C\norm{h}_E^{p-1}.
\end{aligned}
\]
Hence $\mathcal N'$ is Fr\'echet differentiable with continuous derivative $\mathcal N''$, and $\mathcal N\in C^2(E,\R)$.
\end{proof}

For $u\in S_a$, the tangent space is $T_uS_a=\{z\in E:\ip{u}{z}_2=0\}$. Since $\norm{u}_2^2=a>0$, it follows from the Lagrange multiplier rule that $u$ is a critical point of $I$ on $S_a$ if and only if there exists $\mu\in\R$ such that
\[
I'(u)[z]=\langle\cT u,z\rangle-\mathcal N'(u)[z]=\mu\ip{u}{z}_2,\quad z\in E.
\]
This is the weak formulation of~\eqref{eq:main}. If $\mu u+|u|^{p-2}u\in L^2$, it follows from~\eqref{eq:domain-identification} that $u\in D(T)$ and hence that the MIT bag boundary condition holds in the trace sense.

For each $j\ge1$, choose $e_j^-\in\ker(T+\lambda_j)$ with $\norm{e_j^-}_2=1$. Then $\sqrt a\,e_j^-\in S_a$ and
\[
I(\sqrt a\,e_j^-)=-\frac{a\lambda_j}{2}-\frac{a^{\frac{p}{2}}}{p}\norm{e_j^-}_p^p\le-\frac{a\lambda_j}{2}\to-\infty\quad\text{as }j\to\infty.
\]
In particular, $\inf\limits_{S_a}I=-\infty$.

\section{Mass-preserving spectral reduction}\label{sec:reduction}

To carry out the spectral reduction, we first restrict
the positive spectral component to an open cone on
which its form norm is controlled by its $L^2$ norm.
Set $\chi=4\lambda_1$ and
\[
\mathcal C=\{v\in E^+:\norm{v}_E^2<\chi\norm{v}_2^2\}.
\]
For $v\in\mathcal C$, let $\ell=\norm{v}_2$ and define
\[
\mathcal B(v)=\left\{w\in E^-:\norm{w}_E\le\frac{\sqrt m}{2}\ell\right\}.
\]
For $v\in E^+$ and $w\in E^-$ with $\norm{w}_2<\norm{v}_2$, set
\begin{equation}\label{eq:h}
h(v,w)=t(v,w)v+w,\quad t(v,w)=\sqrt{1-\frac{\norm{w}_2^2}{\norm{v}_2^2}}.
\end{equation}
If $v\in\mathcal C$ and $w\in\mathcal B(v)$, then $\norm{w}_2\le\frac{\ell}{2}$ by~\eqref{eq:spectral-bounds}. Hence $t(v,w)\ge\frac{\sqrt{3}}{2}$ and $\norm{h(v,w)}_2^2=t(v,w)^2\ell^2+\norm{w}_2^2=\ell^2$.

\begin{lemma}\label{lem:fiber}
There exists $a_0\in(0,1)$ such that, for every $v\in\mathcal C$ with $\norm{v}_2^2<a_0$, the functional $\Phi_v(w)=I(h(v,w))$ has a unique maximizer $w(v)$ on $\mathcal B(v)$. This maximizer lies in the interior of $\mathcal B(v)$. The maps $v\mapsto w(v)$ and $v\mapsto G(v)=h(v,w(v))$ are of class $C^1$ on $\{v\in\mathcal C:\norm{v}_2^2<a_0\}$, and
\begin{equation}\label{eq:w-estimate}
\norm{w(v)}_E+\norm{G(v)-v}_E\le C\norm{v}_2^{p-1}.
\end{equation}
\end{lemma}

\begin{proof}
Fix $v\in\mathcal C$ with $\ell^2<a_0$, where $\ell=\norm{v}_2$ and $a_0$ will be chosen below. For $w\in\mathcal B(v)$, let $t=t(v,w)$ and $u=tv+w$. Since $\norm{v}_E\le\sqrt\chi\,\ell$ and $\norm{w}_E\le\frac{\sqrt m}{2}\ell$, we have $\norm{u}_E\le C\ell$. From~\eqref{eq:h}, for $z\in E^-$ we obtain
\[
D_wh(v,w)[z]=z-\frac{\ip{w}{z}_2}{\ell^2t}v,\quad D_w^2h(v,w)[z,z]=-A_w(z)v,
\]
where
\[
A_w(z)=\frac{\norm{z}_2^2}{\ell^2t}+\frac{\ip{w}{z}_2^2}{\ell^4t^3}.
\]
Using $t\ge\frac{\sqrt{3}}{2}$, $\norm{w}_2\le\frac{\ell}{2}$, and $m\norm{z}_2^2\le\norm{z}_E^2$, we conclude that
\[
0\le A_w(z)\le\frac{C}{\ell^2}\norm{z}_E^2.
\]

From~\eqref{eq:energy}, we have
\[
\Phi_v(w)=\frac{1}{2}\left(1-\frac{\norm{w}_2^2}{\ell^2}\right)\norm{v}_E^2-\frac{1}{2}\norm{w}_E^2-\mathcal N(u).
\]
With $h_z=D_wh(v,w)[z]$, we obtain
\[
D_w^2\Phi_v(w)[z,z]={}-\norm{z}_E^2-\frac{\norm{v}_E^2}{\ell^2}\norm{z}_2^2-\mathcal N''(u)[h_z,h_z]+A_w(z)\mathcal N'(u)[v].
\]
By Lemma~\ref{lem:nonlinear}, $\mathcal N''(u)[h_z,h_z]\ge0$. Moreover, combining~\eqref{eq:N-bounds} with $\norm{u}_E+\norm{v}_E\le C\ell$, we deduce that
\[
|A_w(z)\mathcal N'(u)[v]|\le\frac{C}{\ell^2}\norm{z}_E^2\norm{u}_E^{p-1}\norm{v}_E\le C\ell^{p-2}\norm{z}_E^2.
\]
Since $p>2$, we can choose $a_0\in(0,1)$ so small that for $\ell^2<a_0$ we have
\begin{equation}\label{eq:concavity}
D_w^2\Phi_v(w)[z,z]\le-\frac{1}{2}\norm{z}_E^2,\quad w\in\mathcal B(v),\quad z\in E^-.
\end{equation}

From $\mathcal N\ge0$, we have $M_v:=\sup\limits_{w\in\mathcal B(v)}\Phi_v(w)\le\frac{1}{2}\norm{v}_E^2$. Let $\{w_n\}\subset\mathcal B(v)$ be a maximizing sequence. Applying~\eqref{eq:concavity} along the segment joining $w_n$ and $w_k$, we obtain
\[
\begin{aligned}
\frac{1}{16}\norm{w_n-w_k}_E^2&\le\Phi_v\left(\frac{w_n+w_k}{2}\right)-\frac{\Phi_v(w_n)+\Phi_v(w_k)}{2}\\
&\le M_v-\frac{\Phi_v(w_n)+\Phi_v(w_k)}{2}\to0\quad\text{as }n,k\to\infty.
\end{aligned}
\]
Thus $\{w_n\}$ is a Cauchy sequence in $E^-$. Since $\mathcal B(v)$ is closed, $w_n\to\bar w$ in $E^-$ for some $\bar w\in\mathcal B(v)$, and $\Phi_v(\bar w)=M_v$ by continuity. For $w\in\partial\mathcal B(v)$, we have $\norm{w}_E^2=\frac{m\ell^2}{4}$. By~\eqref{eq:N-bounds} and $\mathcal N\ge0$, we obtain, for $a_0$ sufficiently small,
\[
\Phi_v(0)-\Phi_v(w)\ge\frac{1}{2}\norm{w}_E^2-\mathcal N(v)\ge\frac{m\ell^2}{8}-C\ell^p>0.
\]
Hence $\bar w\in\operatorname{int}\mathcal B(v)$. By~\eqref{eq:concavity}, $\bar w$ is the unique maximizer of $\Phi_v$ on $\mathcal B(v)$. Set $w(v)=\bar w$.

We next establish the $C^1$ regularity of the maps
$v\mapsto w(v)$ and $v\mapsto G(v)$.
Define
 $\Psi(v,w)=D_w\bigl(I(h(v,w))\bigr)$ on the open set
\[
\left\{(v,w)\in E^+\times E^-:\norm{w}_2<\norm{v}_2\right\}.
\]
Since $I\in C^2(E,\R)$ and $h$ is of class $C^2$, $\Psi$ is of class $C^1$ with values in $(E^-)^*$. At $w=w(v)$, we have $\Psi(v,w)=0$. The bilinear form
\[
\mathfrak b_v[\xi,z]=-\langle D_w\Psi(v,w)[\xi],z\rangle,\quad \xi,z\in E^-,
\]
is bounded. From~\eqref{eq:concavity}, we obtain
\[
\mathfrak b_v[z,z]\ge\frac{1}{2}\norm{z}_E^2,\quad z\in E^-.
\]
By the Lax--Milgram theorem, $D_w\Psi(v,w):E^-\to(E^-)^*$ is an isomorphism. We therefore apply the implicit function theorem to obtain a local $C^1$ map $v'\mapsto\widetilde w(v')$ with $\widetilde w(v)=w(v)$ and $\Psi(v',\widetilde w(v'))=0$. For $v'\in\mathcal C$ sufficiently close to $v$, the strict inequalities
\[
\norm{v'}_2^2<a_0,\quad\norm{\widetilde w(v')}_E<\frac{\sqrt m}{2}\norm{v'}_2
\]
hold by continuity. From~\eqref{eq:concavity} and $\Psi(v',\widetilde w(v'))=0$, we deduce that $\widetilde w(v')=w(v')$. Hence both $w$ and $G$ are of class $C^1$.

Put $w=w(v)$. Using~\eqref{eq:N-bounds}, \eqref{eq:concavity}, and $D_w\Phi_v(w)=0$, we conclude that
\[
\frac{1}{2}\norm{w}_E^2\le-\int_0^1D_w^2\Phi_v(\theta w)[w,w]\,d\theta=D_w\Phi_v(0)[w]=-\mathcal N'(v)[w]\le C\ell^{p-1}\norm{w}_E.
\]
Thus $\norm{w}_E\le C\ell^{p-1}$. With $t=t(v,w)$,
\[
(1-t)\norm{v}_E=\frac{\norm{w}_2^2\norm{v}_E}{\ell^2(1+t)}\le C\ell^{2p-3}\le C\ell^{p-1},
\]
which, together with $G(v)-v=(t-1)v+w$, proves~\eqref{eq:w-estimate}.
\end{proof}

Fix $a\in(0,a_0)$ and set $S_a^+=S_a\cap E^+$. On $S_a^+\cap\mathcal C$ we define
\begin{equation}\label{eq:J}
J(v)=I(G(v))=\max\limits_{w\in\mathcal B(v)}I(h(v,w)).
\end{equation}
By Lemma~\ref{lem:fiber}, $J$ is of class $C^1$.
We use the same notation $J$ for its restrictions
to different mass spheres. The tangent space to $S_a^+$ at $v$ is
\[
T_vS_a^+=\{\xi\in E^+:\ip{v}{\xi}_2=0\}.
\]

\begin{lemma}\label{lem:reduced}
For every $a\in(0,a_0)$ and $v\in S_a^+\cap\mathcal C$,
\begin{equation}\label{eq:J-expansion}
0\le J(v)-I(v)\le Ca^{p-1},
\end{equation}
with $C$ independent of $a$ and $v$. Moreover, if $v$ is a critical point of $J$ on $S_a^+\cap\mathcal C$, then $G(v)$ is a critical point of $I$ on $S_a$.
\end{lemma}

\begin{proof}
Write $w=w(v)$, $t=t(v,w)$, and $u=G(v)=tv+w$. It follows from~\eqref{eq:J} and $h(v,0)=v$ that $J(v)\ge I(v)$. For the upper bound, we have
\[
\langle\cT u,u\rangle=t^2\norm{v}_E^2-\norm{w}_E^2\le\norm{v}_E^2=\langle\cT v,v\rangle.
\]
Since $v\in S_a^+\cap\mathcal C$, we have $\norm{v}_E\le\sqrt{\chi a}$. It follows from~\eqref{eq:w-estimate} that $\norm{u-v}_E\le Ca^{\frac{p-1}{2}}$ and $\norm{u}_E+\norm{v}_E\le C\sqrt a$. By the mean value formula and~\eqref{eq:N-bounds}, we obtain
\[
J(v)-I(v)\le\mathcal N(v)-\mathcal N(u)\le C\bigl(\norm{v}_E^{p-1}+\norm{u}_E^{p-1}\bigr)\norm{u-v}_E\le Ca^{p-1}.
\]

Suppose now that $v$ is a critical point of $J$. Since $\ip{u}{v}_2=at>0$, we may set $\mu=\frac{I'(u)[v]}{\ip{u}{v}_2}$.
Define $\mathscr L_u\in E^*$ by
\[
\langle\mathscr L_u,\varphi\rangle=I'(u)[\varphi]-\mu\ip{u}{\varphi}_2,\quad \varphi\in E .
\]
It suffices to prove that $\mathscr L_u=0$ in $E^*$. The choice of $\mu$ ensures that $\langle\mathscr L_u,v\rangle=0$.

For $z\in E^-$, write
\[
h_z=D_wh(v,w)[z]=z-\frac{\ip{w}{z}_2}{at}v .
\]
By Lemma~\ref{lem:fiber}, $w$ is an interior maximizer, so $I'(u)[h_z]=D_w\Phi_v(w)[z]=0$. Moreover,
\[
\ip{u}{h_z}_2=\ip{w}{z}_2-\frac{\ip{w}{z}_2}{at}\ip{u}{v}_2=0 .
\]
Hence $\langle\mathscr L_u,h_z\rangle=0$. Since $\langle\mathscr L_u,v\rangle=0$, we deduce that $\langle\mathscr L_u,z\rangle=0$ for all $z\in E^-$.

Let $\xi\in T_vS_a^+$ and set $z_\xi=w'(v)[\xi]\in E^-$. By~\eqref{eq:h} and $\ip{v}{\xi}_2=0$, we have $D_vh(v,w)[\xi]=t\xi$. From the chain rule, we obtain
\[
G'(v)[\xi]=t\xi+D_wh(v,w)[z_\xi]=t\xi-\frac{\ip{w}{z_\xi}_2}{at}v+z_\xi.
\]
Applying $\mathscr L_u$ to this identity and using $\langle\mathscr L_u,v\rangle=\langle\mathscr L_u,z_\xi\rangle=0$, we find
\[
\langle\mathscr L_u,G'(v)[\xi]\rangle=t\langle\mathscr L_u,\xi\rangle.
\]
It also follows from $\norm{G(v)}_2^2=\norm{v}_2^2$ that
\[
\ip{u}{G'(v)[\xi]}_2=\ip{v}{\xi}_2=0.
\]
Since $v$ is a critical point of $J=I\circ G$, we obtain
\[
0=dJ(v)[\xi]=I'(u)[G'(v)[\xi]]=\langle\mathscr L_u,G'(v)[\xi]\rangle.
\]
As $t>0$, we conclude that $\langle\mathscr L_u,\xi\rangle=0$ for every $\xi\in T_vS_a^+$. For any $\varphi\in E$, write
\[
\varphi=\varphi^-+cv+\xi,\quad c=\frac{\ip{v}{\varphi^+}_2}{a},\quad\xi=\varphi^+-cv\in T_vS_a^+.
\]
It follows that $\langle\mathscr L_u,\varphi\rangle=0$, and therefore
\[
I'(u)[\varphi]=\mu\ip{u}{\varphi}_2,\quad \varphi\in E .
\]
Hence $u=G(v)$ is a critical point of $I$ on $S_a$.
\end{proof}

\section{Compactness and existence of normalized solutions}\label{sec:existence}

Fix $a\in(0,a_0)$. For every $v\in S_a^+\cap\mathcal C$, we have
\[
\mathcal B(v)=\left\{w\in E^-:\norm{w}_E\le\frac{\sqrt{ma}}{2}\right\}.
\]
Set $c_a=\inf\limits_{v\in S_a^+\cap\mathcal C}J(v)$ and
\[
X_a=\left\{v\in S_a^+:\norm{v}_E^2\le\frac{3\chi a}{4}\right\}.
\]

\begin{proposition}\label{prop:minimizer}
There exists $a_1\in(0,a_0)$ such that, for every $a\in(0,a_1)$,
\begin{equation}\label{eq:min-level}
0<c_a=\min\limits_{v\in X_a}J(v)<\frac{\lambda_1a}{2}.
\end{equation}
For each such $a$, every minimizing sequence for $J$ on $S_a^+\cap\mathcal C$ has a subsequence converging strongly in $E^+$ to a minimizer. Every minimizer $v_a$ satisfies $\norm{v_a}_E^2<\frac{3\chi a}{4}$. For $u_a=G(v_a)$, there exists $\mu_a\in\R$ such that $(\mu_a,u_a)$ is a weak solution of~\eqref{eq:main} and
\begin{equation}\label{eq:existence-estimates}
\norm{u_a}_E\le C\sqrt a,\quad
\norm{u_a^-}_E\le Ca^{\frac{p-1}{2}},\quad
\lambda_1-Ca^{\frac{p-2}{2}}\le\mu_a<\lambda_1.
\end{equation}
\end{proposition}

\begin{proof}
We first show that every minimizing sequence eventually lies in $X_a$. Since $\lambda_1a\le\norm{v}_E^2<\chi a$ for $v\in S_a^+\cap\mathcal C$, it follows from~\eqref{eq:N-bounds} and~\eqref{eq:J-expansion} that, for small $a$,
\begin{equation}\label{eq:J-lower}
J(v)\ge I(v)=\frac{1}{2}\norm{v}_E^2-\mathcal N(v)\ge\frac{\lambda_1a}{2}-Ca^{\frac{p}{2}}>0.
\end{equation}
If $\norm{v}_E^2\ge\frac{3\chi a}{4}$, then
\begin{equation}\label{eq:boundary-level}
J(v)\ge\frac{3\chi a}{8}-Ca^{\frac{p}{2}}>\frac{\lambda_1a}{2}
\end{equation}
for small $a$, since $\chi=4\lambda_1$ and $p>2$.

For $\phi\in\mathcal S_1$, we have $\norm{\sqrt a\,\phi}_E^2=\lambda_1a$ and hence $\sqrt a\,\phi\in X_a$. From~\eqref{eq:J-expansion}, we obtain
\begin{equation}\label{eq:trial-first}
J(\sqrt a\,\phi)=\frac{\lambda_1a}{2}-\frac{a^{\frac{p}{2}}}{p}\norm{\phi}_p^p+O(a^{p-1})<\frac{\lambda_1a}{2}.
\end{equation}
Indeed, $p-1>\frac{p}{2}$ and $\norm{\phi}_p^p\ge|\Omega|^{1-\frac{p}{2}}$ for all $\phi\in\mathcal S_1$ by H\"older's inequality. From~\eqref{eq:J-lower} and~\eqref{eq:trial-first}, we deduce that $0<c_a<\frac{\lambda_1a}{2}$. Let $\{v_n\}$ be a minimizing sequence for $J$ on $S_a^+\cap\mathcal C$. Since $J(v_n)\to c_a$, it follows from~\eqref{eq:boundary-level} that $\norm{v_n}_E^2<\frac{3\chi a}{4}$ for all sufficiently large $n$. Hence $c_a=\inf\limits_{v\in X_a}J(v)$.

Since $\{v_n\}$ is bounded in $E^+$ and the embedding $E\hookrightarrow L^2(\Omega;\C^4)$ is compact, we may pass to a subsequence such that
\[
v_n\rightharpoonup v\quad\text{in }E^+,\quad v_n\to v\quad\text{in }L^2(\Omega;\C^4).
\]
Thus $\norm{v}_2^2=a$ and $\norm{v}_E^2\le\liminf\limits_{n\to\infty}\norm{v_n}_E^2\le\frac{3\chi a}{4}$, so $v\in X_a$. Fix $w=w(v)$ and set
\[
t=\sqrt{1-\frac{\norm{w}_2^2}{a}},\quad F_w(x)=I(tx+w),\quad x\in E^+.
\]
Since $\mathcal B(v_n)=\mathcal B(v)$ and $t(v_n,w)=t(v,w)=t$, we have $J(v_n)\ge F_w(v_n)$ and $J(v)=F_w(v)$. For $\norm{x}_E^2\le\frac{3\chi a}{4}$, it follows from spectral orthogonality that $\norm{tx+w}_E^2=t^2\norm{x}_E^2+\norm{w}_E^2\le\frac{3\chi+m}{4}a$. For small $a$, we deduce from~\eqref{eq:N-bounds} that
\begin{equation}\label{eq:positive-convexity}
\begin{aligned}
F_w''(x)[\xi,\xi]&=t^2\bigl(\norm{\xi}_E^2-\mathcal N''(tx+w)[\xi,\xi]\bigr)\\
&\ge t^2(1-Ca^{\frac{p-2}{2}})\norm{\xi}_E^2\ge\frac{t^2}{2}\norm{\xi}_E^2,\quad \xi\in E^+.
\end{aligned}
\end{equation}
In particular, at $p=3$ the nonlinear estimate follows directly from H\"older's inequality and~\eqref{eq:embedding}:
\[
\mathcal N''(tx+w)[\xi,\xi]\le 2\norm{tx+w}_3\norm{\xi}_3^2
\le C\sqrt a\,\norm{\xi}_E^2.
\]
For all sufficiently large $n$, both $v_n$ and $v$ belong
to the closed ball $\{x\in E^+:\norm{x}_E^2\le\frac{3\chi a}{4}\}$.
By convexity of the ball, the segment joining $v$
and $v_n$ lies in the region where
\eqref{eq:positive-convexity} holds.
Although this segment need not lie in $S_a^+$,
the functional $F_w$ is defined on all of $E^+$.
Applying Taylor's formula and using
\eqref{eq:positive-convexity}, we obtain
\begin{equation}\label{eq:minimizing-strong-estimate}
J(v_n)\ge J(v)+F_w'(v)[v_n-v]+\frac{t^2}{4}\norm{v_n-v}_E^2.
\end{equation}
By weak convergence in $E^+$, we have $F_w'(v)[v_n-v]\to0$ as $n\to\infty$. It follows from~\eqref{eq:minimizing-strong-estimate} and $J(v_n)\to c_a\le J(v)$ that
\[
\frac{t^2}{4}\limsup\limits_{n\to\infty}\norm{v_n-v}_E^2\le c_a-J(v)\le0 .
\]
Since $t\ge\frac{\sqrt{3}}{2}$, we conclude that $v_n\to v$ in $E^+$ and $J(v)=c_a$.

By~\eqref{eq:boundary-level}, every minimizer $v_a$ satisfies $\norm{v_a}_E^2<\frac{3\chi a}{4}$. Thus $v_a$ is a critical point of $J$ on $S_a^+\cap\mathcal C$. From Lemma~\ref{lem:reduced}, we deduce that $u_a=G(v_a)$ satisfies
\[
\cT u_a=\mu_a u_a+|u_a|^{p-2}u_a\quad\text{in }E^*
\]
for some $\mu_a\in\R$. Writing $u_a=t_av_a+w(v_a)$ with $t_a=t(v_a,w(v_a))$ and using~\eqref{eq:w-estimate}, we obtain
$\norm{u_a^-}_E\le Ca^{\frac{p-1}{2}}$ and $\norm{u_a}_E\le C\sqrt a$. Testing the equation against $u_a^+$, we have
\[
\mu_a\norm{u_a^+}_2^2=\norm{u_a^+}_E^2-\mathcal N'(u_a)[u_a^+].
\]
By~\eqref{eq:spectral-bounds}, we have $\norm{u_a^+}_E^2\ge\lambda_1\norm{u_a^+}_2^2$. Using~\eqref{eq:N-bounds} and
$\norm{u_a^+}_E\le\norm{u_a}_E\le C\sqrt a$, we deduce that
\[
|\mathcal N'(u_a)[u_a^+]|\le C\norm{u_a}_E^{p-1}\norm{u_a^+}_E\le Ca^{\frac{p}{2}}.
\]
Since $\norm{u_a^+}_2^2=t_a^2a\ge\frac{3a}{4}$, we conclude that
\[
\mu_a\ge\lambda_1-\frac{Ca^{\frac{p}{2}}}{\norm{u_a^+}_2^2}\ge\lambda_1-Ca^{\frac{p-2}{2}}.
\]
Taking $u_a$ as a test function instead, we obtain
\begin{equation}\label{eq:multiplier-identity}
\mu_a a=2I(u_a)-\frac{p-2}{p}\norm{u_a}_p^p .
\end{equation}
From~\eqref{eq:min-level} and~\eqref{eq:multiplier-identity}, we deduce that $\mu_a\le\frac{2c_a}{a}<\lambda_1$.
\end{proof}

To prove that $u_a\in D(T)$, it suffices, in view
of~\eqref{eq:domain-identification}, to show that
$u_a\in L^{2(p-1)}$.
By the embedding $E\hookrightarrow L^3$ and the
boundedness of $\Omega$, this is immediate for
$2<p\le\frac{5}{2}$.
For $\frac{5}{2}<p\le3$, however, we need to improve
the integrability of the weak solution.
At the critical exponent $p=3$, the mapping property
of $\cT^{-1}$ from $L^{\frac{3}{2}}$ to $L^3$
alone does not improve the integrability of $u_a$.
To overcome this difficulty, we establish two estimates
for the inverse operator and use them to show that
$u_a\in L^6$ for sufficiently small $a$.

By duality, we have the continuous embedding
$L^{\frac{3}{2}}(\Omega;\C^4)\hookrightarrow E^*$,
where the identification is made via the real integral
pairing. Let $R$ denote the restriction of $\cT^{-1}$
to $L^{\frac{3}{2}}(\Omega;\C^4)$.

\begin{lemma}\label{lem:inverse}
For every $f\in L^2(\Omega;\C^4)$, we have
$Rf=T^{-1}f$. Moreover, there exists $C>0$
such that
\begin{equation}\label{eq:inverse-bounds}
\begin{aligned}
\norm{Rf}_3
&\le C\norm{f}_{\frac{3}{2}},
&& f\in L^{\frac{3}{2}}(\Omega;\C^4),\\
\norm{Rf}_6
&\le C\norm{f}_2,
&& f\in L^2(\Omega;\C^4).
\end{aligned}
\end{equation}
\end{lemma}

\begin{proof}
For $f\in L^{\frac{3}{2}}(\Omega;\C^4)$ and $z\in E$, it follows from H\"older's inequality and~\eqref{eq:embedding} that
\[
\left|\Re\int_\Omega f\cdot\overline z\,dx\right|\le\norm{f}_{\frac{3}{2}}\norm{z}_3\le C\norm{f}_{\frac{3}{2}}\norm{z}_E.
\]
Thus $f\in E^*$. Using the isometry of $\cT$ and~\eqref{eq:embedding}, we obtain
\[
\norm{Rf}_3\le C\norm{Rf}_E=C\norm{f}_{E^*}\le C\norm{f}_{\frac{3}{2}} .
\]
For $f\in L^2(\Omega;\C^4)$, we have $Rf=T^{-1}f\in D(T)$ by~\eqref{eq:domain-identification}. From~\eqref{eq:graph-estimate} and the embedding $H^1(\Omega;\C^4)\hookrightarrow L^6(\Omega;\C^4)$, we deduce that
\[
\norm{Rf}_6\le C\norm{Rf}_{H^1}\le C\norm{f}_2.
\]
\end{proof}

\begin{lemma}\label{lem:H1}
For all sufficiently small $a>0$, every solution $u_a=G(v_a)$ obtained in Proposition~\ref{prop:minimizer} belongs to $D(T)$ and satisfies
\begin{equation}\label{eq:H1-estimate}
\norm{u_a}_{H^1}\le C\sqrt a,\quad\norm{|u_a|^{p-2}u_a}_2\le Ca^{\frac{p-1}{2}},
\end{equation}
where $C$ is independent of $a$ and $v_a$.
\end{lemma}

\begin{proof}
Set $U_a=\frac{u_a}{\sqrt a}$ and $\delta_a=a^{\frac{p-2}{2}}$. Then $\norm{U_a}_2=1$ and
\begin{equation}\label{eq:normalized-equation}
\cT U_a=\mu_a U_a+\delta_a|U_a|^{p-2}U_a\quad\text{in }E^*.
\end{equation}
From~\eqref{eq:embedding} and~\eqref{eq:existence-estimates}, we have $|\mu_a|+\norm{U_a}_3\le C$. Let $V_a=\delta_a|U_a|^{p-2}$. It follows from H\"older's inequality that
\[
\norm{V_a}_3\le\delta_a|\Omega|^{\frac{3-p}{3}}\norm{U_a}_3^{p-2}\le C\delta_a.
\]
Define $K_af=R(V_af)$. By H\"older's inequality and the estimates~\eqref{eq:inverse-bounds} in Lemma~\ref{lem:inverse}, we obtain
\[
\norm{K_af}_3\le C\norm{V_af}_{\frac{3}{2}}\le C\delta_a\norm{f}_3,\quad\norm{K_af}_6\le C\norm{V_af}_2\le C\delta_a\norm{f}_6.
\]
Choose $a$ small enough that $C\delta_a\le\frac{1}{2}$. Applying $\cT^{-1}$ to~\eqref{eq:normalized-equation}, we have
\[
U_a-K_aU_a=g_a\quad\text{in }L^3(\Omega;\C^4),\quad g_a=\mu_a R U_a.
\]
Here $V_aU_a\in L^{\frac{3}{2}}$ and $\norm{g_a}_6\le C|\mu_a|\norm{U_a}_2\le C$. Since $\norm{K_a}_{L^6\to L^6}\le\frac{1}{2}$, the equation $W_a-K_aW_a=g_a$ has a unique solution in $L^6$. By the Neumann series expansion, we have
\[
W_a=\sum\limits_{k=0}^{\infty}K_a^kg_a,\quad \norm{W_a}_6\le2\norm{g_a}_6.
\]
The equation $W_a-K_aW_a=g_a$ also holds in $L^3$, since $L^6(\Omega;\C^4)\hookrightarrow L^3(\Omega;\C^4)$ and $K_a$ is defined by the same formula on both spaces. Hence
\[
\norm{U_a-W_a}_3=\norm{K_a(U_a-W_a)}_3\le\frac{1}{2}\norm{U_a-W_a}_3.
\]
Thus $U_a=W_a$ and $\norm{U_a}_6\le C$.

Since $2<2(p-1)\le4$, we have $\norm{U_a}_{2(p-1)}\le C$ by interpolation. Consequently,
\[
f_a=\mu_aU_a+\delta_a|U_a|^{p-2}U_a\in L^2(\Omega;\C^4),\quad \norm{f_a}_2\le|\mu_a|+\delta_a\norm{U_a}_{2(p-1)}^{p-1}\le C.
\]
By~\eqref{eq:graph-estimate} and~\eqref{eq:domain-identification}, we have $U_a=T^{-1}f_a\in D(T)$ and $\norm{U_a}_{H^1}\le C\norm{f_a}_2\le C$. Since $u_a=\sqrt a\,U_a$ and $\norm{|u_a|^{p-2}u_a}_2=a^{\frac{p-1}{2}}\norm{U_a}_{2(p-1)}^{p-1}$, we obtain~\eqref{eq:H1-estimate}.
\end{proof}

\begin{proof}[Proof of Theorem~\ref{thm:main}]
Choose $C$ large enough for both~\eqref{eq:existence-estimates} and~\eqref{eq:H1-estimate}. Since $\lambda_1>m$, we may choose $a_*\in(0,a_1)$ so that Lemma~\ref{lem:H1} applies and $Ca_*^{\frac{p-2}{2}}<\lambda_1-m$. For every minimizer $v_a$ in Proposition~\ref{prop:minimizer}, we have $I(G(v_a))=c_a$. The estimates~\eqref{eq:min-level}, \eqref{eq:existence-estimates}, and~\eqref{eq:H1-estimate} prove~\eqref{eq:main-bounds} and~\eqref{eq:main-level}. It follows from Lemma~\ref{lem:H1} and~\eqref{eq:domain-identification} that $u_a=G(v_a)\in D(T)$ solves~\eqref{eq:main} in $L^2(\Omega;\C^4)$.
\end{proof}

\section{Small-mass asymptotics}\label{sec:asymptotics}

For each sufficiently small $a>0$, choose any minimizer $v_a$ in Proposition~\ref{prop:minimizer} and let $(\mu_a,u_a)$ be the corresponding solution, with $u_a=G(v_a)$. Set $U_a=\frac{u_a}{\sqrt a}$. We first estimate the distance from $U_a$ to
$\mathcal S_1$ and then use the minimality of $v_a$
to prove that
$\operatorname{dist}_{H^1}(U_a,\mathcal M_p)\to0$
as $a\to0^+$.

\begin{lemma}\label{lem:spectral-remainder}
For all sufficiently small $a>0$, we have
\begin{equation}\label{eq:remainder}
\norm{Q_1u_a}_{H^1}\le Ca^{\frac{p-1}{2}}.
\end{equation}
Moreover, $P_1U_a\ne0$ and
\begin{equation}\label{eq:theta}
\theta_a=\frac{P_1U_a}{\norm{P_1U_a}_2}\in\mathcal S_1,\quad\norm{U_a-\theta_a}_{H^1}\le Ca^{\frac{p-2}{2}}.
\end{equation}
The constant $C$ is independent of $a$ and of the choice of $v_a$.
\end{lemma}

\begin{proof}
Choose $\eta>0$ such that $[\lambda_1-\eta,\lambda_1+\eta]\cap\sigma(T)=\{\lambda_1\}$. Let $T_\perp$ be the restriction of $T$ to
$D(T)\cap\mathcal E_1^\perp$, where the orthogonal complement is taken in $L^2(\Omega;\C^4)$. It follows from the spectral theorem that $T_\perp$ is self-adjoint on $\mathcal E_1^\perp$ and $\sigma(T_\perp)=\sigma(T)\setminus\{\lambda_1\}$. For $|\mu-\lambda_1|\le\frac{\eta}{2}$ and $f\in\mathcal E_1^\perp$, we therefore have
\[
\norm{(T_\perp-\mu)^{-1}f}_2\le\frac{2}{\eta}\norm{f}_2.
\]
Put $z=(T_\perp-\mu)^{-1}f$. Using $Tz=f+\mu z$ in~\eqref{eq:graph-estimate}, we obtain
\begin{equation}\label{eq:complement-resolvent}
\norm{(T_\perp-\mu)^{-1}f}_{H^1}\le C\bigl(\norm{f}_2+|\mu|\norm{z}_2\bigr)\le C\norm{f}_2.
\end{equation}

By~\eqref{eq:existence-estimates}, we have $|\mu_a-\lambda_1|\le\frac{\eta}{2}$ for all sufficiently small $a$, uniformly in $v_a$. Since $Q_1D(T)\subset D(T)$ and $TQ_1u=Q_1Tu$ for $u\in D(T)$, we obtain from~\eqref{eq:main} that
\[
(T_\perp-\mu_a)Q_1u_a=Q_1\bigl(|u_a|^{p-2}u_a\bigr).
\]
It follows from~\eqref{eq:H1-estimate} and~\eqref{eq:complement-resolvent} that
\[
\norm{Q_1u_a}_{H^1}\le C\norm{|u_a|^{p-2}u_a}_2\le Ca^{\frac{p-1}{2}}.
\]
Thus $\norm{Q_1U_a}_{H^1}\le Ca^{\frac{p-2}{2}}$. Since $\norm{P_1U_a}_2^2=1-\norm{Q_1U_a}_2^2\ge1-Ca^{p-2}$, $\theta_a$ in~\eqref{eq:theta} is well defined for small $a$. From~\eqref{eq:graph-estimate} and $T\theta_a=\lambda_1\theta_a$, we obtain $\norm{\theta_a}_{H^1}\le C\lambda_1$. Hence
\[
\norm{P_1U_a-\theta_a}_{H^1}=(1-\norm{P_1U_a}_2)\norm{\theta_a}_{H^1}\le C\frac{\norm{Q_1U_a}_2^2}{1+\norm{P_1U_a}_2}\le Ca^{p-2}.
\]
From the preceding estimates and the identity $U_a-\theta_a=Q_1U_a+(P_1U_a-\theta_a)$, we deduce~\eqref{eq:theta}.
\end{proof}

\begin{proof}[Proof of Theorem~\ref{thm:asymptotics}] Estimate~\eqref{eq:complement-bound} follows directly
from Lemma~\ref{lem:spectral-remainder}.
Put $r_a=Q_1u_a$. We have $TP_1u_a=\lambda_1P_1u_a$ and $\ip{r_a}{P_1u_a}_2=0$. Hence, using~\eqref{eq:remainder} and $\norm{(T-\lambda_1)r_a}_2\le C\norm{r_a}_{H^1}$, we obtain
\begin{equation}\label{eq:quadratic-asymptotic}
\ip{Tu_a}{u_a}_2=\lambda_1a+\ip{(T-\lambda_1)r_a}{r_a}_2=\lambda_1a+O(a^{p-1}).
\end{equation}
By the mean value formula and H\"older's inequality,
\[
\bigl|\norm{U_a}_p^p-\norm{\theta_a}_p^p\bigr|\le C\bigl(\norm{U_a}_p^{p-1}+\norm{\theta_a}_p^{p-1}\bigr)\norm{U_a-\theta_a}_p.
\]
By~\eqref{eq:H1-estimate} and the bound for $\theta_a$ in the proof of Lemma~\ref{lem:spectral-remainder}, we have $\norm{U_a}_{H^1}+\norm{\theta_a}_{H^1}\le C$. Using $H^1(\Omega;\C^4)\hookrightarrow L^p(\Omega;\C^4)$ and~\eqref{eq:theta}, we deduce that
\begin{equation}\label{eq:nonlinear-profile}
\norm{U_a}_p^p=\norm{\theta_a}_p^p+O\bigl(a^{\frac{p-2}{2}}\bigr).
\end{equation}
From~\eqref{eq:energy}, \eqref{eq:quadratic-asymptotic}, and~\eqref{eq:nonlinear-profile}, we obtain
\begin{equation}\label{eq:energy-theta}
c_a=I(u_a)=\frac{\lambda_1a}{2}-\frac{a^{\frac{p}{2}}}{p}\norm{\theta_a}_p^p+O(a^{p-1}).
\end{equation}

Fix $\phi\in\mathcal M_p$. By the minimality of $v_a$ and~\eqref{eq:trial-first}, we have
\begin{equation}\label{eq:sharp-upper}
c_a\le J(\sqrt a\,\phi)\le\frac{\lambda_1a}{2}-\frac{M_p}{p}a^{\frac{p}{2}}+Ca^{p-1}.
\end{equation}
Since $\theta_a\in\mathcal S_1$, it follows that $\norm{\theta_a}_p^p\le M_p$. Comparing~\eqref{eq:energy-theta} with~\eqref{eq:sharp-upper}, we obtain
\begin{equation}\label{eq:selection-defect}
0\le M_p-\norm{\theta_a}_p^p\le Ca^{\frac{p-2}{2}}.
\end{equation}
The energy expansion in~\eqref{eq:main-asymptotics} follows from~\eqref{eq:energy-theta} and~\eqref{eq:selection-defect}. Combining~\eqref{eq:nonlinear-profile} with~\eqref{eq:selection-defect}, we also have
\begin{equation}\label{eq:nonlinear-asymptotic}
\norm{u_a}_p^p=a^{\frac{p}{2}}\norm{U_a}_p^p=M_p a^{\frac{p}{2}}+O(a^{p-1}).
\end{equation}
Substituting the preceding energy expansion and~\eqref{eq:nonlinear-asymptotic} into~\eqref{eq:multiplier-identity}, we find that
\[
\mu_a a=2I(u_a)-\frac{p-2}{p}\norm{u_a}_p^p=\lambda_1a-M_pa^{\frac{p}{2}}+O(a^{p-1}).
\]
This proves the frequency expansion in~\eqref{eq:main-asymptotics}. The constants in both error terms are independent of $v_a$.

Let $a_n\to0^+$. For all sufficiently large $n$, choose any minimizer $v_{a_n}$ of $J$ on $S_{a_n}^+\cap\mathcal C$. By the compactness of $\mathcal S_1$, we may pass to a subsequence (not relabeled) such that $\theta_{a_n}\to\phi$ in $H^1(\Omega;\C^4)$ for some $\phi\in\mathcal S_1$. Since $H^1(\Omega;\C^4)\hookrightarrow L^p(\Omega;\C^4)$, we obtain from~\eqref{eq:selection-defect} that
\[
\norm{\phi}_p^p=\lim\limits_{n\to\infty}\norm{\theta_{a_n}}_p^p=M_p.
\]
Hence $\phi\in\mathcal M_p$. It follows from~\eqref{eq:theta} that $U_{a_n}\to\phi$ in $H^1(\Omega;\C^4)$ along the same subsequence.

If~\eqref{eq:profile-limit} failed to hold uniformly, we could choose $a_n\to0^+$ and reduced minimizers for which $\operatorname{dist}_{H^1}(U_{a_n},\mathcal M_p)\ge\varepsilon_0$ for some $\varepsilon_0>0$ and all $n$. By the preceding argument, a subsequence of $\{U_{a_n}\}$ converges in $H^1$ to an element of $\mathcal M_p$, a contradiction.

Let $\phi\in\mathcal M_p$ and set $g=|\phi|^{p-2}\phi$. It follows from the embedding $H^1(\Omega;\C^4)\hookrightarrow L^{2(p-1)}(\Omega;\C^4)$ that $g\in L^2(\Omega;\C^4)$. By the Lagrange multiplier rule on $\mathcal S_1$, with $\mathcal E_1$ regarded as a real vector space, we obtain $P_1g=\gamma\phi$ for some $\gamma\in\R$. Thus $\gamma=\ip{P_1g}{\phi}_2=\norm{\phi}_p^p=M_p$, which proves~\eqref{eq:selection-equation}.
\end{proof}

\begin{remark}\label{rem:double-eigenvalue}
Suppose that $\dim_\C\mathcal E_1=2$. Following \cite[Appendix~A, (A.3)]{Arrizabalaga-2023}, we define the time-reversal operator by
\[
\mathcal K u=
\begin{pmatrix}
-i\sigma_2 & 0\\
0 & -i\sigma_2
\end{pmatrix}\overline u.
\]
From $\sigma_2\overline{\sigma_j}=-\sigma_j\sigma_2$ for $j=1,2,3$, we have $\mathcal K\alpha_j=-\alpha_j\mathcal K$ and $\mathcal K\beta=\beta\mathcal K$. Since $\mathcal K$ is antilinear,
\[
\mathcal K\bigl(I_4+i\beta(\alpha\cdot\nu)\bigr)=\bigl(I_4+i\beta(\alpha\cdot\nu)\bigr)\mathcal K.
\]
As $\mathcal K^2=-\mathrm{Id}$, we have $\mathcal K D(T)=D(T)$. From the identities for $\alpha_j$ and $\beta$, we also obtain $T\mathcal K u=\mathcal K Tu$ for $u\in D(T)$.

Fix $\phi_0\in\mathcal S_1$. The matrix $-i\sigma_2$ is real, orthogonal and skew-symmetric, so
\[
|\mathcal K\phi_0|=|\phi_0|,\quad\phi_0\cdot\overline{\mathcal K\phi_0}=0\quad\text{a.e. in }\Omega.
\]
Thus $\phi_0$ and $\mathcal K\phi_0$ form a complex orthonormal basis of $\mathcal E_1$. For every $\phi=c_1\phi_0+c_2\mathcal K\phi_0$ with $|c_1|^2+|c_2|^2=1$, we have
\[
|\phi|^2=(|c_1|^2+|c_2|^2)|\phi_0|^2=|\phi_0|^2\quad\text{a.e. in }\Omega.
\]
In particular, $\norm{\phi}_p^p=\norm{\phi_0}_p^p$ for every $\phi\in\mathcal S_1$, and hence $\mathcal M_p=\mathcal S_1$. Using
$\theta_a\in\mathcal S_1=\mathcal M_p$ in~\eqref{eq:theta}, we obtain
\[
\operatorname{dist}_{H^1}\left(\frac{u_a}{\sqrt a},\mathcal M_p\right)\le\norm{U_a-\theta_a}_{H^1}\le Ca^{\frac{p-2}{2}}
\]
for every reduced minimizer when $a$ is sufficiently small.
\end{remark}

\backmatter

\section*{Statements and Declarations}

\subsection*{Funding}
This work was partially supported by the National Natural Science Foundation of China (Grant No. 12471102), the Natural Science Foundation of Jilin Province (Grant No. 20250102004JC), and the Research Project of the Education Department of Jilin Province (Grant No. JJKH20250296KJ).

\subsection*{Competing Interests}
The authors declare that they have no competing interests.

\subsection*{Data Availability}
Data sharing is not applicable to this article because no datasets were generated or analysed during the current study.

\subsection*{Declaration of Generative AI and AI-Assisted Technologies}
During the preparation of this work, the authors
used ChatGPT (OpenAI) to assist in developing the
mathematical arguments and proofs and to improve
the presentation of the manuscript.
The authors reviewed and verified the mathematical
arguments, revised the manuscript as necessary,
and take full responsibility for its content.

% Author contribution information is to be confirmed by the authors
% and supplied through the journal's submission interface.

% Bibliography generated using the official sn-mathphys-num.bst and retained
% in alphabetical order (as in V9 and JGA published examples).
% Embedded for single-manuscript-file submission; editable BibTeX is also supplied.

\end{document}